\documentclass[a4paper]{amsart}
\usepackage{amssymb}
\usepackage{tikz}
\usepackage[unicode,hidelinks,
 pdftitle={An Algorithm for Computing Multiplier Ideals of Binomial Ideals},
 pdfauthor={Takafumi Shibuta}]{hyperref}

\numberwithin{equation}{section}
\theoremstyle{plain}
\newtheorem{theorem}{Theorem}[section]
\newtheorem{lemma}[theorem]{Lemma}
\newtheorem{proposition}[theorem]{Proposition}
\newtheorem{corollary}[theorem]{Corollary}
\theoremstyle{definition}
\newtheorem{example}[theorem]{Example}

\newcommand{\J}{\mathcal J}

\newcommand{\C}{\mathbb C}
\newcommand{\R}{\mathbb R}
\newcommand{\Z}{\mathbb Z}
\newcommand{\Q}{\mathbb Q}
\newcommand{\OO}{\mathcal O}
\newcommand{\xx}{\mathbf x}
\newcommand{\ff}{\mathbf f}
\newcommand{\MM}{\mathbf M}
\newcommand{\ttt}{\mathbf t}
\newcommand{\uu}{\mathbf u}
\newcommand{\vv}{\mathbf v}
\newcommand{\ww}{\mathbf w}
\newcommand{\avec}{\mathbf a}
\newcommand{\bb}{\mathbf b}
\newcommand{\qq}{\mathbf q}
\newcommand{\one}{\mathbf 1}
\newcommand{\zero}{\mathbf 0}
\newcommand{\al}{\boldsymbol\alpha}
\newcommand{\be}{\boldsymbol\beta}
\newcommand{\fl}[1]{\lfloor #1\rfloor}
\newcommand{\cl}[1]{\lceil #1\rceil}
\newcommand{\ideal}[1]{\left\langle #1\right\rangle}
\newcommand{\pair}[2]{\langle #1,#2\rangle}
\DeclareMathOperator{\rank}{rank}
\DeclareMathOperator{\conv}{conv}
\DeclareMathOperator{\divi}{div}
\newcommand{\yy}{\mathbf y}
\newcommand{\mm}{\mathbf m}
\newcommand{\kk}{\mathbf k}

\begin{document}
\relpenalty=10000
\binoppenalty=10000
\righthyphenmin=3

\title[Multiplier Ideals of Binomial Ideals]{An Algorithm for Computing\\Multiplier Ideals of Binomial Ideals}
\author{Takafumi Shibuta}
\address{Department of Information Science, Faculty of Science and Engineering, Kyushu Sangyo University, 2-3-1 Matsukadai, Higashi-ku, Fukuoka 813-8503, Japan}
\email{tshibuta@ip.kyusan-u.ac.jp}
\thanks{This work was supported by JSPS KAKENHI Grant Number 22K03334.}


\begin{abstract}
We give an algorithm for computing all jumping numbers and multiplier ideals of a binomial ideal generated by differences of monomials.
The algorithm combines the summation formula for multiplier ideals with Howald's formula for monomial ideals and Teitler's formula for hyperplane arrangements.
\end{abstract}

\maketitle

\section{Introduction}
In the polynomial ring $R=\C[x_1,\ldots,x_n]$, consider an ideal
\[
 I=\ideal{f_1,\ldots,f_r},\qquad f_i=\xx^{\avec_i}-\xx^{\bb_i},
\]
where $\xx=(x_1,\ldots,x_n)$, $\avec_i,\bb_i\in\Z_{\ge0}^n$, and $\avec_i\ne\bb_i$.
We call such an ideal a \emph{pure difference binomial ideal}. For each $f_i$, define its term ideal and exponent difference, respectively, by
\[
 M_i=\ideal{\xx^{\avec_i},\xx^{\bb_i}},\qquad \uu_i=\avec_i-\bb_i.
\]
Our goal is to compute $\J(I^t)$ for every $t\ge0$ directly from the exponent vectors $\avec_i,\bb_i$.

The author developed a method based on $D$-modules for computing multiplier ideals of arbitrary ideals~\cite{Shibuta}.
Computing Gröbner bases in the Weyl algebra can be time-consuming.

The author and Takagi computed the log canonical threshold at the origin by linear programming for two classes of ideals,
namely complete intersection binomial ideals containing no monomials and the defining ideals of monomial curves in affine three-space
\cite{ShibutaTakagi}. Blanco and Encinas gave a procedure for computing the log canonical threshold of any ideal generated by monomials and binomials
\cite{BlancoEncinas}. Thompson described the multiplier ideals of a monomial space curve in terms of the multiplier ideals of its term ideal, symbolic powers of its defining ideal, and finitely many valuation conditions~\cite{Thompson}. He later showed that at most two such conditions suffice~\cite{Thompson2016}.

Our approach combines the summation formula for multiplier ideals~\cite{Takagi,JowMiller}, Howald's formula for monomial ideals~\cite{Howald}, and Teitler's formula for hyperplane arrangements~\cite{Teitler}. The summation formula gives
\[
 \J(I^t)=\sum_{\substack{t_1,\ldots,t_r\ge0\\t_1+\cdots+t_r=t}}
 \J(f_1^{t_1}\cdots f_r^{t_r}).
\]
We first fix the exponents $t_1,\ldots,t_r$ and compute a single mixed multiplier ideal on the right.
Let $h=x_1\cdots x_n$ and set
\[
 \mathbb A_{\C}^n=\operatorname{Spec}R,\qquad
 T=\mathbb G_{m,\C}^n=\operatorname{Spec}R_h.
\]
Proposition~\ref{prop:separation} gives
\[
 \J(f_1^{t_1}\cdots f_r^{t_r})
 =\J(M_1^{t_1}\cdots M_r^{t_r})
 \cap\bigl(\J_T(f_1^{t_1}\cdots f_r^{t_r})\cap R\bigr).
\]
Howald's formula gives the first ideal on the right. To compute the second, observe that on $T$ each $f_i$ is a unit times $\xx^{\uu_i}-1$. In coordinates defined by formal logarithms at a closed point, each hypersurface $f_i=0$ passing through that point becomes a hyperplane with normal vector $\uu_i$. We apply Teitler's formula to this arrangement (Proposition~\ref{prop:torus}) and contract the resulting ideal to $R$ (Corollary~\ref{cor:unified}).

Although the exponents $t_1,\ldots,t_r$ vary continuously in the summation formula, finitely many mixed multiplier ideals suffice to determine $\J(I^t)$ for all $t\ge0$. In Section~\ref{sec:vertices} we factor out the integral powers $f_i^{\fl{t_i}}$ and construct a polyhedral subdivision of the closed unit cube $[0,1]^r$ to analyze the remaining fractional exponents. Let $V$ be the set of all vertices of the subdivision. For $\vv=(v_1,\ldots,v_r)$, write $|\vv|=v_1+\cdots+v_r$. Our main result (Theorem~\ref{thm:vertices}) states that for a fixed sufficiently small $\varepsilon>0$ and every $t\ge0$,
\[
 \J(I^t)=\sum_{\vv\in V}
 I^{\max\{0,\fl{t-|\vv|}+1\}}
 \J(f_1^{(1-\varepsilon)v_1}\cdots f_r^{(1-\varepsilon)v_r}).
\]
Only the exponent of $I$ on the right depends on $t$. Section~\ref{sec:compute} explains how to compute finite generating sets for the multiplier ideals and determine all jumping numbers. Section~\ref{sec:examples} gives two examples.

\section{Reduction to term ideals and the algebraic torus}\label{sec:toric}
For $\vv=(v_1,\ldots,v_r)\in\R^r$ and $S\subseteq\{1,\ldots,r\}$, write
\[
 |\vv|=\sum_{i=1}^r v_i,\qquad \vv(S)=\sum_{i\in S}v_i.
\]
We use the same notation for $\ttt,\al$. We write $\one$ for the vector with all entries equal to $1$ and interpret inequalities between vectors componentwise. We write $\pair{\ww}{\uu}=\sum_{j=1}^n w_j u_j$ for the standard dot product.

Let $X$ be a smooth variety over $\C$ and let $\mathfrak a_1,\ldots,\mathfrak a_r\subseteq\OO_X$ be nonzero coherent ideal sheaves. Choose a simultaneous log resolution $\pi:Y\to X$ of these ideals and write $\mathfrak a_i\OO_Y=\OO_Y(-F_i)$. Let $K_\pi=K_{Y/X}$ denote the relative canonical divisor. For $t_1,\ldots,t_r\ge0$, the mixed multiplier ideal is defined by
\[
 \J_X(\mathfrak a_1^{t_1}\cdots\mathfrak a_r^{t_r})
 =\pi_*\OO_Y\left(K_\pi-\left\lfloor\sum_i t_iF_i\right\rfloor\right)
\]
as in~\cite[Generalization~9.2.8, Remark~9.2.17]{Lazarsfeld}. For an effective $\R$-divisor $D$ on $X$, we define $\J_X(D)$ by replacing $\sum_i t_iF_i$ with $\pi^*D$ on a log resolution of $(X,D)$.

On an affine variety we identify a coherent ideal sheaf with its ideal of global sections. When the ambient variety $X$ is clear from the context, we write $\J$ for $\J_X$. We denote a principal ideal $\ideal{f_i}$ by its generator $f_i$. As in Section~1, let $h=x_1\cdots x_n$ and $T=\operatorname{Spec}R_h$.
Set $\ff=(f_1,\ldots,f_r)$, $\MM=(M_1,\ldots,M_r)$, and $\ttt=(t_1,\ldots,t_r)$, and write
\[
 \J(\ff^{\ttt})=\J(f_1^{t_1}\cdots f_r^{t_r}),\qquad
 \J(\MM^{\ttt})=\J(M_1^{t_1}\cdots M_r^{t_r}).
\]
We write $\J_T$ for multiplier ideals on $T$.
In a monomial $\xx^{\qq}$, the exponent vector $\qq$ ranges over $\Z_{\ge0}^n$.

It follows immediately from the definition that
\[
 \J(\ff^{\ttt'})\subseteq\J(\ff^{\ttt})
 \qquad(\ttt\le\ttt')
\]
and
\[
 \J(\ff^{\ttt})=\J(\ff^{\ttt+\varepsilon\one})
 \qquad(0<\varepsilon\ll1).
\]

The formula for factoring out the integral part of the coefficient of an effective Cartier divisor~\cite[Proposition~9.2.31]{Lazarsfeld} and
the extension of Takagi's summation formula~\cite[Theorem~3.2]{Takagi} to finitely many ideals~\cite[Corollary~2]{JowMiller} give
\begin{gather}
 \J(\ff^{\kk+\al})=f_1^{k_1}\cdots f_r^{k_r}\J(\ff^{\al})
 \qquad(\kk\in\Z_{\ge0}^r,\ \al\in\R_{\ge0}^r),\label{eq:integer}\\
 \J(I^t)=\sum_{\substack{\ttt\ge\zero\\|\ttt|=t}}\J(\ff^{\ttt}).\label{eq:summation}
\end{gather}
Thus it suffices to determine $\J(\ff^{\ttt})$ for $\ttt\in[0,1)^r$.

\begin{proposition}\label{prop:separation}
For every $\ttt\in\R_{\ge0}^r$, we have
\begin{equation}\label{eq:separation}
 \J(\ff^{\ttt})=\J(\MM^{\ttt})\cap\bigl(\J_T(\ff^{\ttt})\cap R\bigr).
\end{equation}
\end{proposition}
\begin{proof}
Choose a simultaneous toric resolution $\pi:Y\to\mathbb A^n$ of the term ideals $M_1,\ldots,M_r$. We describe the construction of such a resolution after the proof. Write $M_i\OO_Y=\OO_Y(-D_i)$.
For each maximal cone $\sigma$ in the fan defining $Y$, let $\yy=(y_1,\ldots,y_n)$ be toric coordinates on the corresponding affine open set $U_\sigma=\operatorname{Spec}\C[\yy]$.
Each $M_i\C[\yy]$ is generated by a single monomial, so $M_i\C[\yy]=\yy^{\mathbf d_i}\C[\yy]$ for some $\mathbf d_i\in\Z_{\ge0}^n$. After factoring out $\yy^{\mathbf d_i}$ from $f_i\circ\pi$, one of the two remaining monomials is $1$. Thus
\[
 f_i\circ\pi=\pm\yy^{\mathbf d_i}(\yy^{\mm_i}-1),\qquad
 \mm_i\in\Z_{\ge0}^n\setminus\{\zero\}.
\]
Hence $\divi(f_i\circ\pi)=D_i+H_i$, where $D_i,H_i$ have local equations $\yy^{\mathbf d_i},\yy^{\mm_i}-1$, respectively.

Fix a point $P\in U_\sigma$. Reorder the variables so that $y_j(P)=0$ for $j\le k$ and $y_j(P)\ne0$ for $j>k$, where $0\le k\le n$. If $P\in H_i$, then $\yy^{\mm_i}(P)=1$, so
the equation of $H_i$ involves only $y_{k+1},\ldots,y_n$. Up to a unit at $P$, a local equation of $D_i$ is a monomial in $y_1,\ldots,y_k$.
Set $D=\sum_i t_iD_i$ and $H=\sum_i t_iH_i$. The product formula~\cite[Proposition~9.5.22]{Lazarsfeld} gives $\J_Y(D+H)=\J_Y(D)\J_Y(H)$.
The stalks $\J_Y(D)_P$ and $\J_Y(H)_P$ are extensions to $\OO_{Y,P}$ of ideals in $\C[y_1,\ldots,y_k]$ and $\C[y_{k+1},\ldots,y_n]$, respectively. Since these polynomial rings have disjoint sets of variables, the product of the two ideals equals their intersection. Moreover, $\pi^*h$ is a unit times a monomial in $y_1,\ldots,y_k$, so $\J_Y(H)_P$ is saturated with respect to $\pi^*h$. Thus
\[
 \J_Y(D+H)=\J_Y(D)\cap\J_Y(H),\qquad
 \bigl(\J_Y(H):(\pi^*h)^\infty\bigr)=\J_Y(H).
\]

Tensor both sides of the first equality with $\OO_Y(K_\pi)$ and push forward by $\pi$. Both operations preserve intersections, so the birational transformation rule~\cite[Theorem~9.2.33, Remark~9.2.34]{Lazarsfeld} gives
\[
 \J(\ff^{\ttt})=\J(\MM^{\ttt})\cap
 \pi_*\bigl(\J_Y(H)\otimes\OO_Y(K_\pi)\bigr).
\]
Since $\J_Y(H)$ is saturated with respect to $\pi^*h$, multiplication by $\pi^*h$ remains injective on $(\OO_Y/\J_Y(H))\otimes\OO_Y(K_\pi)$ after tensoring with the indicated invertible sheaf. By the left exactness of $\pi_*$ and the equality $\pi_*\OO_Y(K_\pi)=\OO_{\mathbb A^n}$, we have an injection
\[
 \OO_{\mathbb A^n}/\pi_*\bigl(\J_Y(H)\otimes\OO_Y(K_\pi)\bigr)
 \hookrightarrow
 \pi_*\bigl((\OO_Y/\J_Y(H))\otimes\OO_Y(K_\pi)\bigr).
\]
Multiplication by $h$ is injective on the right and hence on the left. Thus the second ideal in the intersection is saturated with respect to $h$, and we obtain
\[
\begin{aligned}
 \pi_*\bigl(\J_Y(H)\otimes\OO_Y(K_\pi)\bigr)
 &=\left.\pi_*\bigl(\J_Y(H)\otimes\OO_Y(K_\pi)\bigr)\right|_T\cap R\\
 &=\J_Y(H)|_T\cap R=\J_T(H)\cap R=\J_T(\ff^{\ttt})\cap R.
\end{aligned}
\]
The second equality holds because $\pi$ is an isomorphism over $T$ and $K_\pi$ vanishes on $T=\pi^{-1}(T)$. For the third, we use the fact that the formation of multiplier ideals commutes with pullback by regular morphisms, in particular with localization~\cite[Proposition~1.9]{JM}. The last equality follows from $H_i|_T=\divi(f_i)|_T$, since each $D_i$ vanishes on $T$.
\end{proof}

To compute the first ideal on the right of~\eqref{eq:separation}, we construct a simultaneous toric resolution of the term ideals.
Let $P_i=\conv\{\avec_i,\bb_i\}+\R_{\ge0}^n$ be the Newton polyhedron of $M_i$. For $\ttt\in\R_{\ge0}^r$, set $P(\ttt)=\sum_i t_i\conv\{\avec_i,\bb_i\}+\R_{\ge0}^n$. The normal fan of $P(\one)=P_1+\cdots+P_r$ is the common refinement of the normal fans of the $P_i$. Since $\pair{\ww}{\avec_i}-\pair{\ww}{\bb_i}=\pair{\ww}{\uu_i}$, we obtain this fan by cutting $\R_{\ge0}^n$ along the hyperplanes $\pair{\ww}{\uu_i}=0$ for $1\le i\le r$. Let $W$ be the set of primitive ray generators of the normal fan of $P(\one)$, or equivalently the primitive inward facet normals of this polyhedron. To compute $W$, consider all linearly independent sets of $n-1$ vectors among $\uu_1,\ldots,\uu_r$ and the standard basis vectors (the normals to the coordinate hyperplanes), and list the nonnegative primitive integer vectors orthogonal to each such set.

A smooth refinement of this fan, i.e., a refinement in which the primitive ray generators of each maximal cone form a basis of $\Z^n$, gives a simultaneous toric resolution of the $M_i$~\cite[Sec.~2.6]{Fulton}. Set
\[
 \ell_{\ww}(\ttt)=\min_{\mathbf p\in P(\ttt)}\pair{\ww}{\mathbf p}
 =\sum_i t_i\min\{\pair{\ww}{\avec_i},\pair{\ww}{\bb_i}\}
 \qquad(\ww\in\R_{\ge0}^n).
\]
The mixed version of Howald's formula~\cite{Howald} gives the first ideal on the right of~\eqref{eq:separation} as
\begin{equation}\label{eq:newton}
 \J(\MM^{\ttt})=\ideal{\xx^{\qq}\mid
       \pair{\ww}{\qq+\one}>\ell_{\ww}(\ttt)\quad(\ww\in W)}.
\end{equation}
Indeed, along the divisor corresponding to a primitive ray generator $\ww$ of the smooth refinement, the coefficients of $K_\pi$ and $\sum_i t_iD_i$ are $\pair{\ww}{\one}-1$ and $\ell_{\ww}(\ttt)$, respectively. Distinct monomials remain distinct under pullback, so the terms of lowest order along this divisor cannot cancel. The condition on each monomial is therefore $\pair{\ww}{\qq+\one}-1\ge\fl{\ell_{\ww}(\ttt)}$. Both sides of the inequality in~\eqref{eq:newton} are linear on each cone of the original fan, so it suffices to check the rays in $W$. In particular, the computation does not require a smooth refinement.

\section{Multiplier ideals on the algebraic torus}\label{sec:mixed}
To determine the second ideal on the right of~\eqref{eq:separation}, we first compute the mixed multiplier ideal on $T$. For each nonempty $S\subseteq\{1,\ldots,r\}$, set
\[
 I_S=\ideal{f_i\mid i\in S},\qquad
 \rho(S)=\rank_{\Q}\{\uu_i\mid i\in S\},\qquad
 e_S(\ttt)=\fl{\ttt(S)}-\rho(S)+1.
\]
Let $\mathcal G$ consist of the nonempty sets $S$ such that $\rho(S)<\rho(S_1)+\rho(S_2)$ for every nontrivial partition $S=S_1\sqcup S_2$. This is the standard rank criterion for the connectivity of the matroid represented by $(\uu_i)_{i\in S}$~\cite[Proposition~4.2.1]{Oxley}.

Let $Z,U_1,\ldots,U_k$ be intersections of nonempty subfamilies of a central hyperplane arrangement. We call $\{U_1,\ldots,U_k\}$ a \emph{decomposition} of $Z$ if $Z=U_1\cap\cdots\cap U_k$ is a transversal intersection and, for every intersection $B$ containing $Z$, each $B+U_j$ is again an intersection of hyperplanes in the arrangement and $B=\bigcap_j(B+U_j)$ is transversal. Here the intersection of the empty family is understood to be the ambient space, and transversality means that codimensions add. An intersection is \emph{irreducible} if it admits no nontrivial decomposition ($k\ge2$)~\cite[Definition~1.2, Example~1.3(b)]{Teitler}.

We now reformulate Teitler's formula in terms of the rank condition above. Part~(1) of the following lemma corresponds to the description of the minimal building set in terms of connected flats~\cite[p.~458]{FS}. We include a direct proof for completeness.

\begin{lemma}\label{lem:decomposition}
Let $J\subseteq\{1,\ldots,r\}$. Write $\mathbf z=(z_1,\ldots,z_n)$. On $\mathbb A^n=\operatorname{Spec}\C[\mathbf z]$, set $\lambda_i=\pair{\uu_i}{\mathbf z}$ and $L_i=V(\lambda_i)$ for $i\in J$. We distinguish indices even when they define the same hyperplane. For each nonempty $S\subseteq J$, set $\mathfrak a_S=\ideal{\lambda_i\mid i\in S}$.
\par\noindent (1) For an intersection $Z\ne \mathbb A^n$ of the arrangement $(L_i)_{i\in J}$, set
\[
 S_Z=\{i\in J\mid Z\subseteq L_i\}.
\]
Then $Z$ is irreducible if and only if $S_Z\in\mathcal G$.
\par\noindent (2) For any $\ttt\in\R_{\ge0}^r$, let $D=\sum_{i\in J}t_iL_i$. Then
\[
 \J_{\mathbb A^n}(D)=\bigcap_{\substack{S\in\mathcal G,\ S\subseteq J\\ e_S(\ttt)>0}}\mathfrak a_S^{e_S(\ttt)}.
\]
An empty intersection of ideals is understood to be $\C[\mathbf z]$. The right-hand side is unchanged if $S$ runs over all nonempty subsets of $J$.
\end{lemma}
\begin{proof}
(1) Suppose that $S_Z\notin\mathcal G$. Choose a nontrivial partition $S_Z=S_1\sqcup S_2$ such that $\rho(S_Z)=\rho(S_1)+\rho(S_2)$. Set $U_j=\bigcap_{i\in S_j}L_i$. Then $Z=U_1\cap U_2$ is a transversal intersection. For any intersection $B$ containing $Z$, set $B_j=\bigcap_{i\in S_j,\,B\subseteq L_i}L_i$, with the empty intersection taken to be $\mathbb A^n$. We have $B=B_1\cap B_2$. Since $U_j\subseteq B_j$ and $U_1+U_2=\mathbb A^n$, we obtain $B_1+B_2=\mathbb A^n$ and
\[
 B+U_1=B_1\cap(B_2+U_1)=B_1,\qquad B+U_2=B_2.
\]
Thus $\{U_1,U_2\}$ is a nontrivial decomposition of $Z$.

Conversely, let $\{U_1,\ldots,U_k\}$ be a nontrivial decomposition of $Z$. For $i\in S_Z$, the intersection $L_i=\bigcap_{j=1}^k(L_i+U_j)$ is transversal. Since $\operatorname{codim}L_i=1$, the hyperplane $L_i$ contains exactly one $U_j$. Hence the sets $S_{U_j}$ for $1\le j\le k$ partition $S_Z$, and
\[
 \rho(S_Z)=\operatorname{codim}Z=\sum_{j=1}^k\operatorname{codim}U_j=\sum_{j=1}^k\rho(S_{U_j}).
\]
Subadditivity of rank now gives $\rho(S_Z)=\rho(S_{U_1})+\rho(S_Z\setminus S_{U_1})$, so $S_Z\notin\mathcal G$.

(2) If $J=\varnothing$, the assertion is immediate since $D=0$. Assume $J\ne\varnothing$. We interpret nonpositive powers of ideals as the unit ideal and let $Z$ range over all intersections other than $\mathbb A^n$. On Teitler's log resolution, the coefficients of the pullback of $D$ and of the relative canonical divisor along the prime divisor corresponding to $Z$ are $\ttt(S_Z)$ and $\rho(S_Z)-1$, respectively~\cite[Lemma~2.1]{Teitler}. Thus in the mixed case the exponent in Teitler's formula is $e_{S_Z}(\ttt)$, and we obtain
\[
\begin{aligned}
 \J_{\mathbb A^n}(D)&=\bigcap_Z\mathfrak a_{S_Z}^{e_{S_Z}(\ttt)}
 =\bigcap_{\varnothing\ne S\subseteq J}\mathfrak a_S^{e_S(\ttt)}\\
 &\subseteq\bigcap_{\substack{S\in\mathcal G\\S\subseteq J}}\mathfrak a_S^{e_S(\ttt)}
 \subseteq\bigcap_{Z\ \mathrm{irreducible}}\mathfrak a_{S_Z}^{e_{S_Z}(\ttt)}=\J_{\mathbb A^n}(D).
\end{aligned}
\]
The first equality is Teitler's formula applied to all intersections~\cite[Theorem~1.4]{Teitler}. For the second, set $Z=\bigcap_{i\in S}L_i$. Then $\mathfrak a_S=\mathfrak a_{S_Z}$, $\rho(S)=\rho(S_Z)$, and $S\subseteq S_Z$, so $e_S(\ttt)\le e_{S_Z}(\ttt)$. The first inclusion follows from the definition of $\mathcal G$, and the second from $S_Z\subseteq J$ and part~(1). The last equality is Teitler's formula applied to the irreducible intersections~\cite[Example~1.3(b), Theorem~1.4]{Teitler}.
\end{proof}

\begin{proposition}\label{prop:torus}
For every $\ttt\in\R_{\ge0}^r$, we have
\begin{equation}\label{eq:torus}
 \J_T(\ff^{\ttt})
 =\bigcap_{\substack{S\in\mathcal G\\e_S(\ttt)>0}}(I_SR_h)^{e_S(\ttt)}.
\end{equation}
The empty intersection is understood to be $R_h$. The right-hand side is unchanged if we replace $\mathcal G$ by the family of all nonempty subsets.
\end{proposition}
\begin{proof}
Fix a closed point $p=(p_1,\ldots,p_n)\in T$ and set $A=\widehat{\OO}_{T,p}$ and $J=\{i\mid f_i(p)=0\}$. The formal logarithms
\[
 z_j=\log\left(\frac{x_j}{p_j}\right)
 =\frac{x_j-p_j}{p_j}
 -\frac{(x_j-p_j)^2}{2p_j^2}
 +\frac{(x_j-p_j)^3}{3p_j^3}
 -\cdots
\]
give coordinates in which $A=\C[[z_1,\ldots,z_n]]$. We use the notation of Lemma~\ref{lem:decomposition} for this choice of $J$. If $i\in J$, then $p^{\uu_i}=1$, so $f_i=\xx^{\bb_i}(\exp(\lambda_i)-1)$ is a unit times $\lambda_i$ in $A$. If $i\notin J$, then $f_i$ is a unit. Hence
\[
 I_S A=\begin{cases}
 \mathfrak a_S A & (S\subseteq J),\\
 A & (S\not\subseteq J).
 \end{cases}
\]
The formation of multiplier ideals commutes with pullback by the regular morphisms $\operatorname{Spec} A\to T$ and $\operatorname{Spec} A\to \mathbb A^n$ induced by completion~\cite[Proposition~1.9]{JM}. The same proof works in the mixed case using a simultaneous log resolution. Thus, setting $D=\sum_{i\in J}t_iL_i$, we have $\J_T(\ff^{\ttt})A=\J_{\mathbb A^n}(D)A$. Lemma~\ref{lem:decomposition}(2) and flatness of completion now give~\eqref{eq:torus} over $A$. The same argument applies when we replace $\mathcal G$ by the family of all nonempty subsets. The assertion follows by faithful flatness of completion at each closed point.
\end{proof}

\begin{corollary}\label{cor:unified}
For every $\ttt\in\R_{\ge0}^r$, we have
\begin{equation}\label{eq:mix}
 \J(\ff^{\ttt})=\J(\MM^{\ttt})\cap\bigcap_{\substack{S\in\mathcal G\\e_S(\ttt)>0}}\bigl(I_S^{e_S(\ttt)}:h^\infty\bigr).
\end{equation}
The empty intersection is understood to be $R$. The right-hand side is unchanged if we replace $\mathcal G$ by the family of all nonempty subsets.
\end{corollary}
\begin{proof}
Contract both sides of~\eqref{eq:torus} in Proposition~\ref{prop:torus} to $R$ and use
\[
 (I_SR_h)^e\cap R=I_S^e:h^\infty.
\]
The result follows from Proposition~\ref{prop:separation}.
\end{proof}

\section{Reduction to a finite sum by polyhedral subdivision}\label{sec:vertices}
Write the exponent vector in~\eqref{eq:summation} as $\ttt=\kk+\al$, separating its integral and fractional parts. The fractional part $\al$ ranges over the half-open unit cube $[0,1)^r$. For a fixed sum of its coordinates, set
\[
 K_{\ff}(s)=\sum_{\substack{\al\in[0,1)^r\\|\al|=s}}\J(\ff^{\al})\qquad(s\ge0).
\]
Since the products $f_1^{k_1}\cdots f_r^{k_r}$ with $|\kk|=j$ generate $I^j$, equations~\eqref{eq:integer} and~\eqref{eq:summation} give
\begin{equation}\label{eq:frac-bin}
 \J(I^t)=\sum_{j=0}^{\fl t}I^jK_{\ff}(t-j).
\end{equation}
We interpret an empty sum as the zero ideal. In particular, $K_{\ff}(0)=R$ and, for $s\ge r$, we have $K_{\ff}(s)=0$.

To express $K_{\ff}(s)$ as a finite sum, we subdivide the closure of $[0,1)^r$ into polytopes. By~\eqref{eq:newton}, the membership of a monomial $\xx^{\qq}$ can change only when $\ell_{\ww}(\ttt)=\pair{\ww}{\qq+\one}$ for some $\ww\in W$. Moreover, in~\eqref{eq:mix}, if $\ttt(S)<\rho(S)$, then $e_S(\ttt)\le0$, so the ideal indexed by $S$ imposes no condition. We subdivide the closed unit cube $[0,1]^r$ by the following hyperplanes, where $\qq\in\Z_{\ge0}^n$ and $k\in\Z$.
\begin{gather*}
 \ell_{\ww}(\ttt)=\pair{\ww}{\qq+\one}\qquad(\ww\in W,\ \pair{\ww}{\qq+\one}<\ell_{\ww}(\one)),\\
 \ttt(S)=k\qquad(S\in\mathcal G,\ \rho(S)\le k<|S|).
\end{gather*}
For each $\ww\in W$, the bound on the positive integer $\pair{\ww}{\qq+\one}$ leaves only finitely many possible values. Thus only finitely many distinct hyperplanes occur. Let $V$ be the set of all vertices of the resulting polytopes. To find them, include the boundary hyperplanes $t_i=0,1$ and intersect each set of $r$ hyperplanes with linearly independent normals. Keep only the intersection points in $[0,1]^r$.

For each vertex $\vv\in V$, set
\[
 B_{\vv}:=\J(\ff^{(1-\varepsilon)\vv})\qquad(0<\varepsilon\ll1).
\]
In particular, $B_{\zero}=R$. For every vertex we have $(1-\varepsilon)\vv\in[0,1)^r$.

Fix $a\ge0$. For sufficiently small $\varepsilon>0$ and any positive integer $N$, the inequality $N>(1-\varepsilon)a$ is equivalent to $N\ge a$. If $\vv(S)>0$, then $\fl{(1-\varepsilon)\vv(S)}=\cl{\vv(S)}-1$, so $e_S((1-\varepsilon)\vv)=\cl{\vv(S)}-\rho(S)$. If $\vv(S)=0$, then $e_S((1-\varepsilon)\vv)\le0$. Thus~\eqref{eq:newton} and Corollary~\ref{cor:unified} give
\begin{equation}\label{eq:vertex-bin}
 B_{\vv}=
 \ideal{\xx^{\qq}\ \middle|\
    \pair{\ww}{\qq+\one}\ge\ell_{\ww}(\vv)\ \ (\ww\in W)
 }
 \cap\bigcap_{\substack{S\in\mathcal G\\\vv(S)>\rho(S)}}\bigl(I_S^{\cl{\vv(S)}-\rho(S)}:h^\infty\bigr).
\end{equation}
Since $V,W,\mathcal G$ are finite, a single $\varepsilon$ works for all vertices, and $B_{\vv}$ is independent of the choice of sufficiently small $\varepsilon>0$. We call the two ideals intersected in~\eqref{eq:vertex-bin} the \emph{monomial part} and the \emph{torus part} of $B_{\vv}$, respectively. We use the same terminology for the decomposition of $\J(\ff^{\al})$ in~\eqref{eq:mix}.

\begin{lemma}\label{lem:vertex-inclusion}
Let $P$ be a closed polytope of the subdivision. For every $\al\in P\cap[0,1)^r$ and every vertex $\vv$ of $P$, we have
\[
 \J(\ff^{\al})\subseteq B_{\vv}.
\]

\end{lemma}
\begin{proof}
Set $\ttt_\lambda=(1-\lambda)\al+\lambda\vv$ for $0<\lambda<1$. Since $\al,\vv\in P$, each hyperplane of the subdivision either contains all the points $\ttt_\lambda$ or misses them all. Thus, by~\eqref{eq:newton} and~\eqref{eq:mix}, $\J(\ff^{\ttt_\lambda})$ is independent of $\lambda$.
Since $\al\ge\zero$ and $\vv\le\one$, we have
\[
 \begin{aligned}
 \ttt_\varepsilon
 &=(1-\varepsilon)\al+\varepsilon\vv
 \le\al+\varepsilon\one,\\
 \ttt_{1-\varepsilon}
 &=\varepsilon\al+(1-\varepsilon)\vv
 \ge(1-\varepsilon)\vv.
 \end{aligned}
\]
Hence, for sufficiently small $\varepsilon>0$, right-continuity and monotonicity give
\[
 \J(\ff^{\al})=\J(\ff^{\al+\varepsilon\one})
 \subseteq\J(\ff^{\ttt_\varepsilon})
 =\J(\ff^{\ttt_{1-\varepsilon}})
 \subseteq\J(\ff^{(1-\varepsilon)\vv})=B_{\vv}.
\]
\end{proof}

\begin{theorem}\label{thm:vertices}
For all $s,t\ge0$, we have
\begin{gather}
 K_{\ff}(s)=\sum_{\substack{\vv\in V\\|\vv|>s}}B_{\vv},\label{eq:vertices}\\
 \J(I^t)=\sum_{\vv\in V} I^{\max\{0,\fl{t-|\vv|}+1\}}B_{\vv}.\label{eq:direct}
\end{gather}
\end{theorem}
\begin{proof}
Let $\al\in[0,1)^r$ with $|\al|=s$. Since the subdivision is finite, we may choose $\delta>0$ sufficiently small so that $\al+\delta\one$ lies in the cube and every closed polytope of the subdivision containing $\al+\delta\one$ also contains $\al$.
Fix such a polytope $P$ and choose a vertex $\vv$ maximizing the sum of the coordinates on $P$. Then $|\vv|\ge|\al+\delta\one|>s$, and Lemma~\ref{lem:vertex-inclusion} gives $\J(\ff^{\al})\subseteq B_{\vv}$.

Conversely, if $|\vv|>s$, then $\be=(s/|\vv|)\vv$ lies in $[0,1)^r$ and satisfies $|\be|=s$. For sufficiently small $\varepsilon>0$ we have $\be\le(1-\varepsilon)\vv$, so $B_{\vv}\subseteq\J(\ff^{\be})\subseteq K_{\ff}(s)$. This proves~\eqref{eq:vertices}.

Substituting~\eqref{eq:vertices} into~\eqref{eq:frac-bin} gives
\[
 \J(I^t)=\sum_{j=0}^{\fl t}I^j\sum_{\substack{\vv\in V\\j>t-|\vv|}}B_{\vv}.
\]
By the definition of multiplier ideals and monotonicity in the exponent,
\[
 I^{\fl t+1}\subseteq\J(I^{\fl t+1})\subseteq\J(I^t).
\]
We may therefore increase the upper limit of the outer sum to $\fl t+1$. For each vertex $\vv$, the smallest nonnegative integer satisfying $j>t-|\vv|$ is $\max\{0,\fl{t-|\vv|}+1\}$. Since the ideals $I^jB_{\vv}$ form a descending chain as $j$ increases, it suffices to retain the term for this smallest $j$. This gives~\eqref{eq:direct}.
\end{proof}

\section{Computing generators and jumping numbers}\label{sec:compute}
By Theorem~\ref{thm:vertices}, finite generating sets for the ideals $B_{\vv}$ at the vertices $\vv\in V$ yield a finite generating set for $\J(I^t)$ for any $t\ge0$. We first compute generators of $B_{\vv}$ and then use them to determine all jumping numbers of $I$.

We begin with the monomial part of $B_{\vv}$ in~\eqref{eq:vertex-bin}. Recall that for $0<\varepsilon\ll1$,
\[
 \J(\MM^{(1-\varepsilon)\vv})
 =\left\langle\xx^{\qq}\ \middle|\,
 \pair{\ww}{\qq+\one}\ge\ell_{\ww}(\vv)\quad(\ww\in W)\right\rangle.
\]
Let $\mathbf d$ be defined by
\[
 \xx^{\mathbf d}=\prod_i\operatorname{lcm}(\xx^{\avec_i},\xx^{\bb_i}).
\]
We claim that
\[
 \xx^{\qq}\in\J(\MM^{(1-\varepsilon)\vv})
 \implies \gcd(\xx^{\qq},\xx^{\mathbf d})\in\J(\MM^{(1-\varepsilon)\vv}).
\]
Indeed, $\ell_{\ww}(\vv)$ is linear in $\ww$ on each cone of the normal fan of $P(\one)$. Thus the inequalities for $\ww\in W$ hold if and only if they hold for all $\ww\in\R_{\ge0}^n$, giving
\[
 \xx^{\qq}\in\J(\MM^{(1-\varepsilon)\vv})
 \iff \qq+\one\in P(\vv).
\]
Set $q'_j=\min\{q_j,d_j\}$ for each $j$, so that $\xx^{\qq'}=\gcd(\xx^{\qq},\xx^{\mathbf d})$. Since $0\le v_i\le 1$, every point $\mathbf p$ of $\sum_i v_i\conv\{\avec_i,\bb_i\}$ satisfies $p_j\le\sum_i\max\{a_{ij},b_{ij}\}=d_j$ for all $j$. Hence $\mathbf p\le\qq+\one$ if and only if $\mathbf p\le\qq'+\one$, proving the claim. It follows that every minimal monomial generator of $\J(\MM^{(1-\varepsilon)\vv})$ divides $\xx^{\mathbf d}$.

For any monomial $\xx^{\qq}$, the vertices $\vv$ for which $\xx^{\qq}$ belongs to the monomial part of $B_{\vv}$ form the set
\[
 V_{\qq}=\{\vv\in V\mid
 \ell_{\ww}(\vv)\le\pair{\ww}{\qq+\one}\quad(\ww\in W)\}.
\]
Equivalently, $V_{\qq}=\{\vv\in V\mid\qq+\one\in P(\vv)\}$. For each $\vv\in V$, the minimal monomial generators of this part are precisely the minimal elements under divisibility of the finite set
\[
 \{\xx^{\qq}\mid \qq\le\mathbf d,\ \vv\in V_{\qq}\}.
\]

We examine the divisors of $\xx^{\mathbf d}$ in an order compatible with divisibility. If $\one\in V_{\qq}$, then $V_{\qq}=V$ since $\ell_{\ww}(\vv)\le\ell_{\ww}(\one)$ for every $\vv\in V$ and $\ww\in W$. We can then discard all proper multiples of $\xx^{\qq}$, as none can be a minimal generator at any vertex.

The torus part of $B_{\vv}$ is an intersection of saturations $I_S^e:h^\infty$. Both operations can be performed using Gröbner bases~\cite[Chap.~4, Sec.~3, Theorem~11 and Sec.~4, Theorem~14(ii)]{CLO}. Intersecting the torus part with the monomial part gives generators for $B_{\vv}$ by~\eqref{eq:vertex-bin}. For each vertex, multiply the generators of $B_{\vv}$ by those of the corresponding power of $I$ in~\eqref{eq:direct}. Collecting these products over all vertices gives a finite generating set for $\J(I^t)$.

We next describe when the monomial parts alone suffice to compute $K_{\ff}(s)$. Set $c(\qq)=\max_{\vv\in V_{\qq}}|\vv|$. This maximum exists because $V_{\qq}$ is finite and $\zero\in V_{\qq}$. Since $V_{\qq}\subseteq[0,1]^r$, we have $0\le c(\qq)\le r$. For any $s\ge0$,
\begin{equation}\label{eq:mon-threshold}
 K_{\MM}(s):=\sum_{\substack{\al\in[0,1)^r\\|\al|=s}}\J(\MM^{\al})
 =\ideal{\xx^{\qq}\mid s<c(\qq)}.
\end{equation}
Indeed, applying the proof of~\eqref{eq:vertices} to the monomial parts gives
\[
 K_{\MM}(s)=\sum_{\substack{\vv\in V\\|\vv|>s}}\J(\MM^{(1-\varepsilon)\vv}).
\]
Since the summands are monomial ideals, a monomial $\xx^{\qq}$ belongs to this sum if and only if $|\vv|>s$ for some $\vv\in V_{\qq}$, or equivalently, $s<c(\qq)$.

Set $\kappa=\min\{\rho(S)\mid\varnothing\ne S\subseteq\{1,\ldots,r\},\ \rho(S)<|S|\}$, taking the minimum of the empty set to be $\infty$.
Suppose that $\al\in[0,1)^r$ and $|\al|<\kappa$. For each nonempty $S$, either $\rho(S)=|S|$, in which case $\al(S)<|S|=\rho(S)$, or $\rho(S)<|S|$, in which case $\al(S)\le|\al|<\kappa\le\rho(S)$. Thus~\eqref{eq:mix} gives $\J(\ff^{\al})=\J(\MM^{\al})$, and hence $K_{\ff}(s)=K_{\MM}(s)$ for $0\le s<\kappa$. In particular, if the exponent differences are linearly independent, then $\kappa=\infty$ and no computation on the torus is needed.

We now determine the jumping numbers of $I$. A positive real number $t$ is a \emph{jumping number} of $I$ if $\J(I^t)\subsetneq\J(I^{t-\delta})$ for all sufficiently small $\delta>0$.

\begin{proposition}\label{prop:jumps}
Every jumping number of $I$ belongs to
\[
 \{|\vv|+j\mid \vv\in V,\ j\in\Z_{\ge0}\}\cap\R_{>0}.
\]
Moreover, adding nonnegative integers to the jumping numbers in $(0,r]$ gives precisely the set of all jumping numbers of $I$.
\end{proposition}
\begin{proof}
In~\eqref{eq:direct}, the exponent of $I$ corresponding to the vertex $\vv$ can change only at $t=|\vv|+j$ with $j\in\Z_{\ge0}$. This proves the first assertion. The second follows from Ein--Lazarsfeld--Smith--Varolin~\cite[Remarks~1.14, 1.16]{ELSV}, since $I$ is generated by $r$ elements.
\end{proof}

Set $d=\rho(\{1,\ldots,r\})$. Every integer at least $d$ is a jumping number of $I$. Indeed, the change of coordinates by formal logarithms in Section~\ref{sec:mixed} shows that the completed local ring at each closed point of $V(IR_h)$ is isomorphic to a formal power series ring in $n-d$ variables over $\C$. Hence $V(IR_h)$ is smooth of codimension $d$. Computing the multiplier ideal by blowing up this smooth center gives $\J(I^t)R_h=(IR_h)^{\max\{0,\fl t-d+1\}}$. At every integer $t\ge d$ the ideal on the right decreases strictly at the identity of the torus.

Arrange the distinct candidates in $(0,r]$ from Proposition~\ref{prop:jumps} in increasing order, with $0$ added at the beginning of the list. If $\tau_i<\tau_{i+1}$ are two consecutive values in this list, then $\J(I^t)=\J(I^{\tau_i})$ for every $\tau_i\le t<\tau_{i+1}$. For each candidate $\tau_i$ that is not an integer greater than or equal to $d$, we can therefore use Gröbner bases to compare the ideals given by~\eqref{eq:direct} at $\tau_i$ and $\tau_{i-1}$.

\section{Examples}\label{sec:examples}
The calculations and figures in this section were produced using auxiliary programs implemented with the assistance of ChatGPT. The computational results were independently verified by hand.

Throughout this section, let $r=2$ and write $\vv=(a,b)$. Since $K_{\ff}(s)=0$ for $s\ge2$, equation~\eqref{eq:frac-bin} gives
\[
 \J(I^t)=
 \begin{cases}
 K_{\ff}(t)&(0\le t<1),\\
 K_{\ff}(t)+I K_{\ff}(t-1)&(1\le t<2),\\
 I\J(I^{t-1})&(t\ge2).
 \end{cases}
\]

\begin{example}[Linearly dependent exponent differences]\label{ex:plane}
Let $R=\C[x,y]$ and $I=\ideal{x^2-y^2,x^3-y^3}$. Set $g=x-y$ and $\mathfrak m=\ideal{x,y}$.
The exponent differences are $(2,-2)$ and $(3,-3)$, both of which define the same line $w_x=w_y$. Thus
\[
 W=\{(1,0),(0,1),(1,1)\}.
\]
Since
\[
 \ell_{\ww}(a,b)=(2a+3b)\min\{w_x,w_y\},
\]
the only nonzero linear form is $\ell_{(1,1)}(a,b)=2a+3b$.
Moreover, $\rho(\{1,2\})=1$ and
\[
 I=g\ideal{x+y,x^2+xy+y^2}=g\ideal{x+y,x^2},\qquad
 I:(xy)^\infty=\ideal{g}.
\]
Thus, by Corollary~\ref{cor:unified}, for $(a,b)\in[0,1)^2$ the condition on the torus is divisibility by $g$ precisely when $a+b\ge1$.

For $\ww=(1,1)$ we have $\pair{\ww}{\qq+\one}=q_1+q_2+2$, so we subdivide the closed unit square by the lines $a+b=1$ and $2a+3b=m$ for $m=2,3,4$.

By~\eqref{eq:vertex-bin}, at each vertex we have
\[
 B_{(a,b)}=\mathfrak m^{\max\{0,\cl{2a+3b}-2\}}
 \cap\begin{cases} R &(a+b\le1),\\ \ideal{g}&(a+b>1).\end{cases}
\]
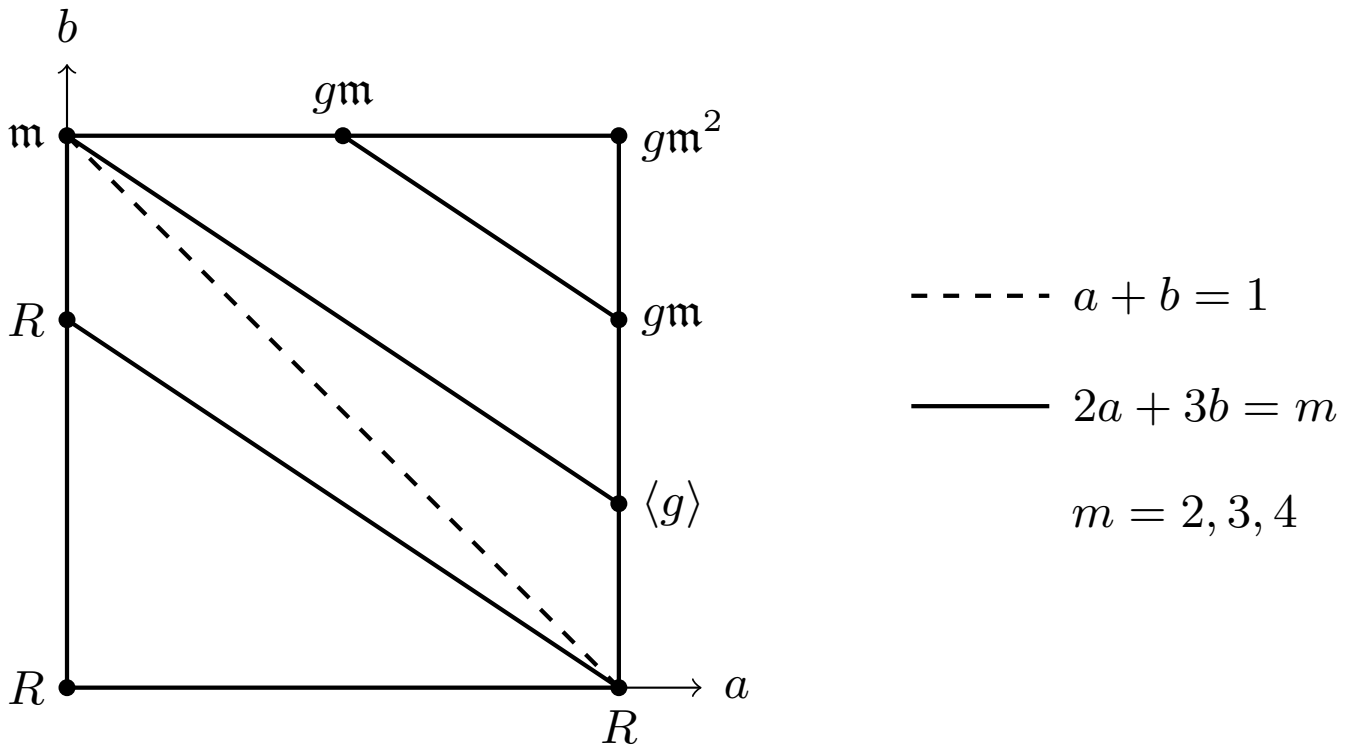
\begin{figure}[htbp]
\centering
\begin{tikzpicture}[x=3.65cm,y=3.65cm, every node/.style={font=\small,inner sep=4pt}]
\draw[thick] (0,0) rectangle (1,1);
\draw[thick] (0,2/3)--(1,0) (0,1)--(1,1/3) (.5,1)--(1,2/3);
\draw[thick,dashed] (0,1)--(1,0);
\foreach \x/\y in {0/0,0/1,0/0.666667,1/0,1/0.333333,1/0.666667,0.5/1,1/1}
 \fill (\x,\y) circle (1.6pt);
\node[left] at (0,0) {$R$};
\node[left] at (0,2/3) {$R$};
\node[left] at (0,1) {$\mathfrak m$};
\node[below] at (1,0) {$R$};
\node[right] at (1,1/3) {$\ideal{g}$};
\node[right] at (1,2/3) {$g\mathfrak m$};
\node[right] at (1,1) {$g\mathfrak m^2$};
\node[above] at (.5,1) {$g\mathfrak m$};
\draw[->] (0,1)--(0,1.13) node[above] {$b$};
\draw[->] (1,0)--(1.15,0) node[right] {$a$};
\draw[thick,dashed] (1.53,.71)--(1.78,.71) node[right,black] {$a+b=1$};
\draw[thick] (1.53,.51)--(1.78,.51) node[right,black] {$2a+3b=m$};
\node[right] at (1.78,.31) {$m=2,3,4$};
\end{tikzpicture}
\caption{The vertex set $V$ and the ideal $B_{(a,b)}$ at each vertex $(a,b)$. The figure was generated by a program implemented with the assistance of ChatGPT.}
\label{fig:example1}
\end{figure}

By~\eqref{eq:vertices}, $K_{\ff}(s)$ is the sum of the ideals labeling the vertices with $a+b>s$ in Figure~\ref{fig:example1}. For instance, when $s=4/3$, the vertex $(1,1/3)$ drops out of the sum. The three remaining vertices contribute $g\mathfrak m,g\mathfrak m,g\mathfrak m^2$, whose sum is $g\mathfrak m$. Reading the other values from Figure~\ref{fig:example1} in the same way gives the following table.
\[
\renewcommand{\arraystretch}{1.2}
\begin{array}{c|cccc}
 s &[0,1)&[1,4/3)&[4/3,5/3)&[5/3,2)\\ \hline
 K_{\ff}(s)&R&\ideal{g}&g\mathfrak m&g\mathfrak m^2
\end{array}
\]
For $1\le t<2$ we have $K_{\ff}(t-1)=R$, so
$\J(I^t)=K_{\ff}(t)+I$. Using $g\mathfrak m^2\subseteq I\subsetneq g\mathfrak m$, we obtain the following table, where $\J(I^2)=I\J(I)=gI$.
\[
\renewcommand{\arraystretch}{1.2}
\begin{array}{c|cccc}
 t &[0,1)&[1,4/3)&[4/3,5/3)&[5/3,2)\\ \hline
 \J(I^t)&R&\ideal{g}&g\mathfrak m&I
\end{array}
\]
By Proposition~\ref{prop:jumps}, the jumping numbers are $\{1,4/3,5/3\}+\Z_{\ge0}$.
\end{example}
\begin{example}[A monomial space curve]\label{ex:curve}
Consider the monomial space curve parametrized by $(x,y,z)=(u^4,u^5,u^6)$.

Its defining ideal is $I=\ideal{y^2-xz,x^3-z^2}\subset R=\C[x,y,z]$. The exponent differences
$(-1,2,-1),(3,0,-2)$ are linearly independent, so $\kappa=\infty$ and $K_{\ff}(s)=K_{\MM}(s)$ for every $s\ge0$. Moreover, for each nonempty $S$ we have $\vv(S)\le|S|=\rho(S)$. Thus~\eqref{eq:vertex-bin} shows that each $B_{\vv}$ equals its monomial part.

Consider the three coordinate planes and the two planes $2w_y=w_x+w_z$ and $3w_x=2w_z$. Taking the nonnegative primitive integer vectors along their pairwise intersections gives
\[
 W=\{(1,0,0),(0,1,0),(0,0,1),(0,1,2),(2,1,0),(2,0,3),(4,5,6)\}.
\]
For $\ww=(w_x,w_y,w_z)\in W$, we have
\[
 \ell_{\ww}(a,b)
 =a\min\{2w_y,w_x+w_z\}+b\min\{3w_x,2w_z\}.
\]
Thus $\ell_{\ww}=0$ for the three coordinate vectors, and for the other four we obtain
\[
\renewcommand{\arraystretch}{1.2}
\begin{array}{c|cccc}
 \ww &(0,1,2)&(2,1,0)&(2,0,3)&(4,5,6)\\ \hline
 \ell_{\ww}(a,b)&2a&2a&6b&10a+12b
\end{array}
\]
Among the inequalities in~\eqref{eq:vertex-bin} that test membership of $x^iy^jz^k$, those corresponding to $\ww=(0,1,2),(2,1,0)$ are, respectively,
\[
 j+2k+3\ge2a,\qquad 2i+j+3\ge2a.
\]
Both hold throughout the closed unit square. Thus at each vertex $(a,b)$ we have $x^iy^jz^k\in B_{(a,b)}$ if and only if the following two inequalities hold.
\begin{equation}\label{eq:curve-ineq}
 \begin{cases}
 6b\le 2i+3k+5,\\
 10a+12b\le4i+5j+6k+15.
 \end{cases}
\end{equation}

In~\eqref{eq:curve-ineq}, the only value below $6$ on the right of the first inequality is $5$, and the values below $22$ on the right of the second are $15,19,20,21$. We therefore subdivide the closed unit square as shown in Figure~\ref{fig:example2}.
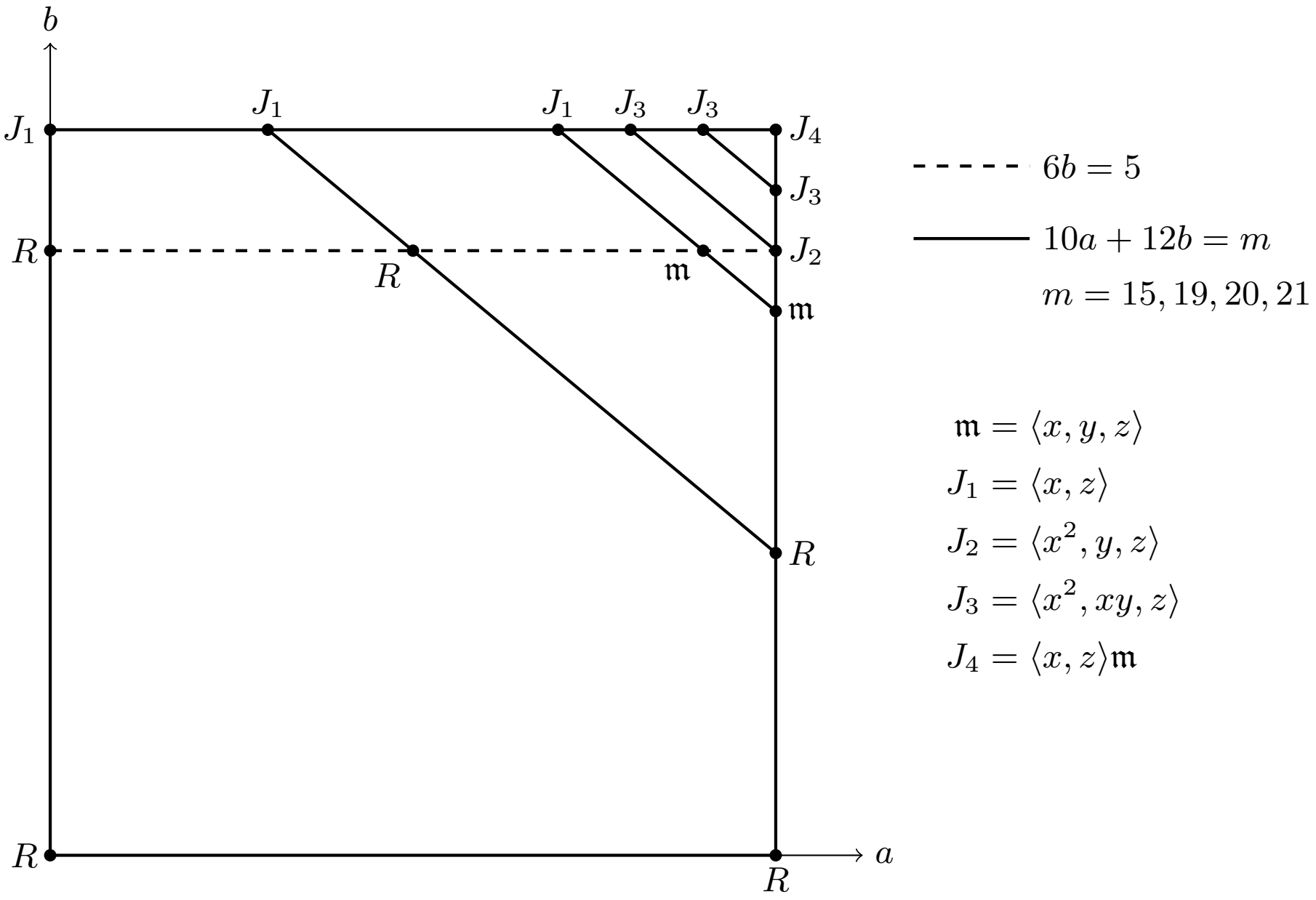
\begin{figure}[htbp]
\centering
\begin{tikzpicture}[x=6.6cm,y=6.6cm,every node/.style={font=\small,inner sep=3pt}]
\draw[thick] (0,0) rectangle (1,1);
\draw[thick,dashed] (0,5/6)--(1,5/6);
\foreach \k in {15,19,20,21}{
  \draw[thick] ({(\k-12)/10},1)--(1,{(\k-10)/12});
}
\foreach \x/\y in {0/0,1/0,0/1,1/1,0/{5/6},.5/{5/6},.9/{5/6},1/{5/6},
  .3/1,.7/1,.8/1,.9/1,1/{5/12},1/{3/4},1/{11/12}}
  \fill (\x,\y) circle (1.6pt);
\node[left] at (0,0) {$R$};
\node[left] at (0,1) {$J_1$};
\node[below] at (1,0) {$R$};
\node[left] at (0,5/6) {$R$};
\node[below left] at (.5,5/6) {$R$};
\node[below left] at (.9,5/6) {$\mathfrak m$};
\foreach \x/\L in {.3/J_1,.7/J_1,.8/J_3,.9/J_3}
  \node[above] at (\x,1) {$\L$};
\foreach \y/\L in {{5/12}/R,{3/4}/\mathfrak{m},{5/6}/J_2,{11/12}/J_3,1/J_4}
  \node[right] at (1,\y) {$\L$};
\draw[->] (0,1)--(0,1.12) node[above] {$b$};
\draw[->] (1,0)--(1.12,0) node[right] {$a$};
\draw[thick,dashed] (1.19,.95)--(1.35,.95) node[right] {$6b=5$};
\draw[thick] (1.19,.85)--(1.35,.85) node[right] {$10a+12b=m$};
\node[right] at (1.35,.77) {$m=15,19,20,21$};
\node[anchor=west] at (1.19,.43) {$\begin{array}{r@{\;}c@{\;}l}
\mathfrak m&=&\langle x,y,z\rangle\\[4pt]
J_1&=&\langle x,z\rangle\\[4pt]
J_2&=&\langle x^2,y,z\rangle\\[4pt]
J_3&=&\langle x^2,xy,z\rangle\\[4pt]
J_4&=&\langle x,z\rangle\mathfrak m
\end{array}$};
\end{tikzpicture}
\caption{The vertex set $V$ and the ideal $B_{(a,b)}$ at each vertex $(a,b)$. The figure was generated by a program implemented with the assistance of ChatGPT.}
\label{fig:example2}
\end{figure}

To compute the sum in~\eqref{eq:vertices}, it suffices to consider the vertices on the right edge $a=1$ of the square. Indeed, suppose that $x^iy^jz^k\in B_{(a,b)}$. If $a+b\le1$, the monomial also satisfies~\eqref{eq:curve-ineq} at $(1,0)$. If $a+b>1$, moving from $(a,b)$ to $(1,a+b-1)$ preserves the sum of the coordinates and does not increase either left-hand side. Let $(1,b')$ be the highest point on the right edge at which this monomial satisfies~\eqref{eq:curve-ineq}. Then $1+b'\ge a+b$. This point is either the upper right corner $(1,1)$ or the intersection of a subdivision line with the right edge, so it belongs to $V$. Thus whenever $a+b>s$, the monomial already occurs in the sum over the vertices on the right edge.

Reading up the right edge gives
\[
\renewcommand{\arraystretch}{1.2}
\begin{array}{c|cccccc}
 b&0&5/12&3/4&5/6&11/12&1\\ \hline
 B_{(1,b)}&R&R&\mathfrak m&J_2&J_3&J_4
\end{array}
\]
Since these ideals form a descending chain as $b$ increases, for $s<2$ we have $K_{\ff}(s)=B_{(1,b)}$, where $b$ is the smallest value in the table satisfying $1+b>s$.
\[
\renewcommand{\arraystretch}{1.2}
\begin{array}{c|ccccc}
 s &[0,17/12)&[17/12,7/4)&[7/4,11/6)&[11/6,23/12)&[23/12,2)\\ \hline
 K_{\ff}(s)&R&\mathfrak m&J_2&J_3&J_4
\end{array}
\]
For $1\le t<2$, we have $K_{\ff}(t-1)=R$ and hence $\J(I^t)=K_{\ff}(t)+I$. For $t<2$ we have $x^3,z^2,xz\in K_{\ff}(t)$, so the relation $y^2-xz\in I$ gives
$\J(I^t)=K_{\ff}(t)+\ideal{y^2}$. Thus, at $t=11/6$, all positive powers of $y$ cease to belong to $K_{\ff}(t)$, whereas among these powers only $y$ ceases to belong to the multiplier ideal.

At $t=2$ we have $\J(I^2)=I\J(I)=I\subsetneq\ideal{x,y,z}^2$. This gives the following table.
\[
\renewcommand{\arraystretch}{1.2}
\begin{array}{c|ccccc}
 t &[0,17/12)&[17/12,7/4)&[7/4,11/6)&[11/6,23/12)&[23/12,2)\\ \hline
 \J(I^t)&R&\mathfrak m&\ideal{x^2,y,z}&\ideal{x^2,xy,y^2,z}&\mathfrak m^2
\end{array}
\]
By Proposition~\ref{prop:jumps}, the jumping numbers are $\{17/12,7/4,11/6,23/12,2\}+\Z_{\ge0}$.
\end{example}

\section*{Declaration of generative AI and AI-assisted technologies in the manuscript preparation process}
ChatGPT was used for literature searches, translation into English, English language editing, checking mathematical proofs, and the implementation of programs for computations and figure generation. All computational results were independently verified by hand. The author reviewed the outputs and takes full responsibility for the content of this article.

\end{document}